\documentclass[12pt,reqno]{article}
\usepackage{lmodern}
\usepackage{amsmath,amsthm,amsfonts,amssymb,mathrsfs}
\usepackage{graphicx,cite,enumerate,tikz}
\newtheorem{thm}{Theorem}[section]
\newtheorem{lem}{Lemma}[section]
\newtheorem{coro}{Corollary}[section]
\newtheorem{prop}{Proposition}[section]
\newtheorem{conj}{Conjecture}[section]
\theoremstyle{definition}

\newtheorem{example}{Example}[section]
\newtheorem{remark}{Remark}[section]
\numberwithin{equation}{section}
\newcommand{\des}{\operatorname{des}}
\newcommand{\ides}{\operatorname{ides}}
\newcommand{\pk}{\operatorname{pk}}
\newcommand{\Pin}{\operatorname{Pin}}
\newcommand{\Val}{\operatorname{Val}}
\newcommand{\Sn}{\mathfrak S_n}
\newcommand{\bmd}{\mathbf d}
\newcommand{\R}{\mathbb R}
\newcommand{\Z}{\mathbb Z}

\title{Gamma-positivity of inverse descent polynomials\\
with a fixed pinnacle set}
\author{Hongyue Tang, Xue Yan\footnote{Corresponding author.
\newline\hspace*{5mm}\textit{Email addresses:}
hytang@qfnu.edu.cn (H. Tang), yanxueyx@126.com (X. Yan).}}
\date{\footnotesize
School of Mathematical Sciences,\\
Qufu Normal University, Qufu 273165, PR China}

\begin{document}
\maketitle

\begin{abstract}
An inverse descent polynomial enumerates permutations by the number
of descents of their inverses.
Gessel and Zhuang conjectured that these polynomials are
$\gamma$-positive for permutations with a fixed number of peaks
and for permutations with a fixed pinnacle set.
We prove the second conjecture using decreasing binary trees and
compatible polynomials, and deduce the first as a corollary.


\end{abstract}

\section{Introduction}

Let $\mathfrak S_n$ denote the set of permutations of
$[n]=\{1,2,\ldots,n\}$, where $n\geq1$.
A \emph{descent} of $\pi=\pi(1)\pi(2)\cdots\pi(n)\in\Sn$
is an index $i\in[n-1]$ such that $\pi(i)>\pi(i+1)$.
Write $\des(\pi)$ for the number of descents and
$\ides(\pi)=\des(\pi^{-1})$ for the number of inverse descents.
In this paper, the \emph{inverse descent polynomial} of a set of
permutations is the sum of $x^{\ides(\pi)+1}$ over the permutations $\pi$
in the set, with the exponent convention of~\cite{GZ2024}.
For the full symmetric group $\Sn$, this gives the classical
\emph{Eulerian polynomial}
\begin{equation}\label{ag1}
A_n(x)=\sum_{\pi\in\Sn}x^{\des(\pi)+1}
      =\sum_{\pi\in\Sn}x^{\ides(\pi)+1},
\end{equation}
where the second equality follows from the bijection
$\pi\mapsto\pi^{-1}$.
The Eulerian polynomials and their refinements have been extensively studied;
see, for example,~\cite{P2015}.

A polynomial $f(x)\in\R[x]$ is \emph{symmetric with center of symmetry
$n/2$} if $f(x)=x^nf(1/x)$, where $n\in\Z_{\geq0}$.
Every such polynomial has a unique expansion
\begin{equation}\label{eq:gamma-definition}
f(x)=\sum_{k=0}^{\lfloor n/2\rfloor}
\gamma_kx^k(1+x)^{n-2k}.
\end{equation}
It is called \emph{$\gamma$-positive} if $\gamma_k\geq0$ for all $k$.
In particular, the zero polynomial is $\gamma$-positive with any prescribed
center $n/2$.
Gamma-positivity implies symmetry and unimodality and occurs in many
enumerative and geometric settings; see~\cite{A2018} for a survey.
Foata and Sch\"utzenberger~\cite{FS1970} proved that the Eulerian
polynomials are $\gamma$-positive.
Related results for descent polynomials were obtained by
Br\"and\'en~\cite{B2008}.
For the joint distribution of descents and inverse descents,
Lin~\cite{L2016} proved Gessel's conjecture on the refined
$\gamma$-positivity of the two-sided Eulerian polynomials.

Gessel and Zhuang~\cite{GZ2024} studied the joint distribution of peaks
and inverse descents and proposed two further $\gamma$-positivity
conjectures.
An index $i\in\{2,\ldots,n-1\}$ is a \emph{peak} of $\pi$ if
$\pi(i-1)<\pi(i)>\pi(i+1)$.
Let $\pk(\pi)$ be the number of peaks.
The inverse descent polynomial of the permutations with $k$ peaks is
\begin{equation}\label{eq:peak-refinement}
\widehat A_{n,k}(x)
=\sum_{\substack{\pi\in\Sn\\\pk(\pi)=k}}x^{\ides(\pi)+1}.
\end{equation}

\begin{conj}[{\cite[Conjecture~7.2]{GZ2024}}]\label{C1.1}
For $n\geq1$ and $0\leq k\leq\lfloor(n-1)/2\rfloor$,
the polynomial $\widehat A_{n,k}(x)$ is $\gamma$-positive
with center of symmetry $(n+1)/2$.
\end{conj}

The second conjecture prescribes the values at the peaks.
The \emph{pinnacle set} of $\pi$ is
\[
\Pin(\pi)=\{\pi(i):2\leq i\leq n-1,\
\pi(i-1)<\pi(i)>\pi(i+1)\}.
\]
Davis, Nelson, Petersen and Tenner~\cite{DNPT2018} characterized admissible
pinnacle sets and obtained recurrences for enumerating permutations with
prescribed pinnacle sets.
Diaz-Lopez, Harris, Huang, Insko and Nilsen~\cite{DHHIN2021} used a
modification of the Foata--Strehl action to obtain an enumeration formula
by further recording the values at valleys.
Efficient recurrences for counting permutations with prescribed pinnacle
sets were also obtained by Fang~\cite{F2022} and by Falque, Novelli and
Thibon~\cite{FNT2024}.

Gessel and Zhuang~\cite{GZ2024} considered the refinement by inverse descents.
For $S\subseteq[n]$, the inverse descent polynomial of the permutations
with pinnacle set $S$ is
\begin{equation}\label{eq:B}
\widehat A^{\ides}_{n,S}(x)
=\sum_{\substack{\pi\in\Sn\\\Pin(\pi)=S}}x^{\ides(\pi)+1}.
\end{equation}

\begin{conj}[{\cite[Conjecture~7.3]{GZ2024}}]\label{C1.2}
For $n\geq1$ and $S\subseteq[n]$,
the polynomial $\widehat A^{\ides}_{n,S}(x)$ is $\gamma$-positive
with center of symmetry $(n+1)/2$.
\end{conj}

Since $|\Pin(\pi)|=\pk(\pi)$, Conjecture~\ref{C1.2} implies
Conjecture~\ref{C1.1} by summing over the pinnacle sets of size $k$.
Our main result proves the stronger conjecture.

\begin{thm}\label{T1.1}
For $n\geq1$ and $S\subseteq[n]$, there exist nonnegative integers
$\gamma_{n,S,j}$ such that
\begin{equation}\label{eq:main}
\widehat A^{\ides}_{n,S}(x)
=\sum_{j=0}^{\lfloor(n+1)/2\rfloor}
\gamma_{n,S,j}x^j(1+x)^{n+1-2j}.
\end{equation}
\end{thm}

The proof refines~\eqref{eq:B} by also fixing the valley set.
Under the classical bijection with decreasing binary trees, fixing these
two sets is equivalent to fixing the number of children at every label.
We prove that the inverse descent polynomial for each such class is
real-rooted by an insertion recurrence that preserves compatibility.
Reversal preserves the class and gives its symmetry, so real-rootedness
implies $\gamma$-positivity.

The organization of this paper is as follows.
The organization of this paper is as follows.
In section~2, we recall compatible polynomials and the results used in the proof.
In section~3, we introduce decreasing binary trees and prove that inverse descent polynomials with a fixed degree vector are real-rooted.
In section~4, we prove Conjecture~\ref{C1.1} and Conjecture~\ref{C1.2} of Gessel and Zhuang.

\section{Compatible polynomials}

We recall two results on compatible polynomials and an elementary
consequence needed for the insertion recurrence.
A polynomial in $\R[x]$ is \emph{real-rooted} if all its zeros are real.
We regard the zero polynomial as real-rooted.
A finite family $f_0(x),\ldots,f_m(x)$ is \emph{compatible} if
every nonnegative linear combination of its members is real-rooted.
It is \emph{pairwise compatible} if $f_i(x)$ and $f_j(x)$ are compatible
for all $0\leq i,j\leq m$.
Chudnovsky and Seymour~\cite{CS2007} introduced compatibility in their
study of independence polynomials of claw-free graphs and proved the
following criterion.

\begin{lem}[{\cite{CS2007}}]\label{L2.1}
A finite family of real polynomials with positive leading coefficients
is compatible if and only if it is pairwise compatible.
\end{lem}

We say that a sequence $(f_0(x),\ldots,f_m(x))$ satisfies
condition \textup{(C)} if its members have nonnegative coefficients and
\begin{enumerate}[(i)]
\item $f_0(x),\ldots,f_m(x)$ are compatible;
\item $xf_i(x)$ and $f_j(x)$ are compatible whenever $0\leq i<j\leq m$.
\end{enumerate}
Zero terms are allowed.
The next lemma is a special case of the compatibility-preserving
transformation of Savage and Visontai~\cite[Theorem~2.3]{SV2015}.
We include the reduction that permits zero terms.

\begin{lem}\label{L2.2}
Suppose that $(f_0(x),\ldots,f_h(x))$ satisfies condition \textup{(C)},
where $h\geq1$, and define
\begin{equation}\label{eq:g-general}
g_j(x)=x\sum_{L=0}^{j}f_L(x)+\sum_{L=j+1}^{h}f_L(x),
\qquad 0\leq j<h.
\end{equation}
Then $(g_0(x),\ldots,g_{h-1}(x))$ satisfies condition \textup{(C)}.
\end{lem}

\begin{proof}
If $h=1$, \textup{(C)(ii)} gives the real-rootedness of
$g_0(x)=xf_0(x)+f_1(x)$.
We may therefore assume $h\geq2$.
If every $f_i(x)$ is zero, there is nothing to prove.
Otherwise, we list the nonzero terms in their original order as
$p_1(x),\ldots,p_s(x)$ and put
\[
t_j=\#\{i:0\leq i\leq j,\ f_i(x)\neq0\}.
\]
Then $0\leq t_0\leq\cdots\leq t_{h-1}\leq s$ and
\[
g_j(x)=x\sum_{a=1}^{t_j}p_a(x)+\sum_{a=t_j+1}^{s}p_a(x).
\]
If $s=1$, the sequence consists of copies of $p_1(x)$ followed by copies
of $xp_1(x)$, so \textup{(C)} holds.
For $s\geq2$, the polynomials $p_a(x)$ have positive leading coefficients
and satisfy the hypotheses of~\cite[Theorem~2.3]{SV2015}.
By that theorem, the $g_j(x)$ are pairwise compatible, and $xg_i(x)$ and
$g_j(x)$ are compatible for $i<j$.
Since each $g_j(x)$ is nonzero with nonnegative coefficients,
Lemma~\ref{L2.1} gives \textup{(C)(i)}.
\end{proof}

The next lemma handles the choice of a left or right child at a vertex
with one child.

\begin{lem}\label{L2.3}
Suppose that $(f_0(x),\ldots,f_{h-1}(x))$ satisfies condition
\textup{(C)}, where $h\geq1$. Define
\begin{equation}\label{eq:adjacent}
b_0(x)=f_0(x),\qquad b_h(x)=f_{h-1}(x),\qquad
b_i(x)=f_{i-1}(x)+f_i(x)\quad(1\leq i<h).
\end{equation}
Then $(b_0(x),\ldots,b_h(x))$ satisfies condition \textup{(C)}.
\end{lem}

\begin{proof}
Every nonnegative linear combination of the $b_i(x)$ is a nonnegative
linear combination of the $f_i(x)$, so \textup{(C)(i)} holds.
For each $i$, let $I_i$ be the set of indices appearing in $b_i(x)$.
Thus $I_0=\{0\}$, $I_h=\{h-1\}$, and $I_i=\{i-1,i\}$ for $0<i<h$.
For \textup{(C)(ii)}, fix $i<j$, so that $r\leq s$ for all $r\in I_i$
and $s\in I_j$.
Consider the nonzero members of
\begin{equation}\label{eq:cross-family1}
\{xf_r(x):r\in I_i\}\ \cup\ \{f_s(x):s\in I_j\}
\end{equation}
Condition \textup{(C)} gives pairwise compatibility within each of the
two sets and compatibility across the sets when $r<s$.
For $r=s$, the two polynomials are compatible because
$(ax+b)f_r(x)$ is real-rooted for $a,b\geq0$.
Thus Lemma~\ref{L2.1} gives compatibility of the nonzero members
in~\eqref{eq:cross-family1}.
Since $xb_i(x)$ and $b_j(x)$ are sums of these polynomials,
they are compatible.
\end{proof}

We will also use the following consequence of real-rootedness.

\begin{lem}[{\cite[Lemma~4.1]{B2004}}]\label{L2.4}
Let $f(x)\in\R[x]$ have nonnegative coefficients and be symmetric
with center of symmetry $n/2$, where $n\in\Z_{\geq0}$.
If $f(x)$ is real-rooted, then it is $\gamma$-positive
with center of symmetry $n/2$.
\end{lem}

\section{Real-rootedness for fixed pinnacle and valley sets}

In this section we prove real-rootedness for inverse descent polynomials
with fixed pinnacle and valley sets.
We encode these sets by the numbers of children in a decreasing binary tree.

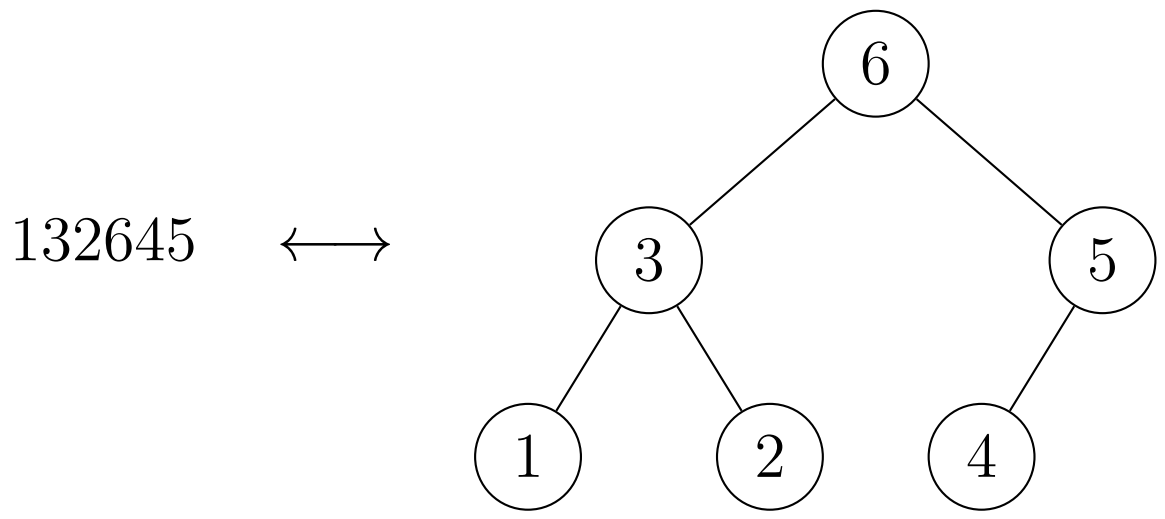
\begin{figure}[htbp]
\centering
\[
132645
\quad\longleftrightarrow\quad
\begin{tikzpicture}[
  baseline=(current bounding box.center),
  level distance=13mm,
  level 1/.style={sibling distance=30mm},
  level 2/.style={sibling distance=16mm},
  every node/.style={circle,draw,minimum size=7mm,inner sep=0pt},
  edge from parent/.style={draw}
]
\node {$6$}
  child {
    node {$3$}
    child {node {$1$}}
    child {node {$2$}}
  }
  child {
    node {$5$}
    child {node {$4$}}
    child[missing] {}
  };
\end{tikzpicture}
\]
\caption{The decreasing ordered binary tree corresponding to $132645$.}
\label{fig:decreasing-tree}
\end{figure}

An \emph{ordered binary tree} has a left and a right child position at
each vertex, either of which may be empty.
A tree labeled by $[n]$ is \emph{decreasing} if every parent has a larger
label than each of its children.
Recall the classical bijection between permutations and decreasing
ordered binary trees; see, for example,~\cite[Section~6.2]{NT2023}.
For a permutation $\pi$, take its largest entry as the root and apply
the construction recursively to the subwords on either side.
The inverse map is inorder traversal: read the left subtree, the root,
and then the right subtree.
Figure~\ref{fig:decreasing-tree} illustrates this correspondence.

Set $\pi(0)=\pi(n+1)=\infty$ and define the \emph{valley set} by
\[
\Val(\pi)=\{\pi(i):1\leq i\leq n,\
\pi(i-1)>\pi(i)<\pi(i+1)\}.
\]
Thus $\Val(\pi)$ records the values at valleys; this is called the
\emph{vale set} in~\cite{DHHIN2021}.
Let $d_v(\pi)$ be the number of children of the vertex labeled $v$.
The vertex $\pi(i)$ has a left child exactly when $\pi(i-1)<\pi(i)$.
Indeed, if the left subtree is nonempty, its last vertex is the inorder
predecessor of $\pi(i)$ and has a smaller label.
Otherwise the predecessor, if it exists, is an ancestor and has a larger
label; if it does not exist, the boundary value is $\infty$.
Similarly, $\pi(i)$ has a right child exactly when $\pi(i)>\pi(i+1)$.
Consequently,
\begin{equation}\label{eq:degree-sets}
d_v(\pi)=2\ \Longleftrightarrow\ v\in\Pin(\pi),\qquad
d_v(\pi)=0\ \Longleftrightarrow\ v\in\Val(\pi).
\end{equation}

For $\bmd=(d_1,\ldots,d_n)\in\{0,1,2\}^n$, let
\begin{equation}\label{eq:class}
\mathcal C_{\bmd}
=\{\pi\in\Sn:d_v(\pi)=d_v\text{ for all }v\in[n]\},
\qquad
F_{\bmd}(x)=\sum_{\pi\in\mathcal C_{\bmd}}x^{\ides(\pi)}.
\end{equation}
We call $\bmd$ \emph{admissible} if $\mathcal C_{\bmd}\neq\varnothing$.
By~\eqref{eq:degree-sets}, fixing $\bmd$ is equivalent to fixing both
the pinnacle and valley sets.
The inverse descent polynomial of $\mathcal C_{\bmd}$ is $xF_{\bmd}(x)$,
so it suffices to prove that $F_{\bmd}(x)$ is real-rooted.

\begin{prop}\label{P3.1}
For every admissible $\bmd\in\{0,1,2\}^n$,
the polynomial $F_{\bmd}(x)$ is real-rooted.
\end{prop}

\begin{proof}
For $n=1$, we have $\bmd=(0)$ and $F_{(0)}(x)=1$.
Assume $n\geq2$.
We construct the tree in the order $n,n-1,\ldots,1$.
When we insert a vertex $v$, we reserve $d_v$ child positions for
later insertions. We call these positions \emph{slots}.
If $d_v=1$, we choose either the left or the right position.
If $d_v=2$, we reserve both.
After placing the root $n$, we insert each label in an existing slot.
Every tree corresponding to a permutation in $\mathcal C_{\bmd}$
arises from exactly one sequence of choices.

Once the labels $r,r+1,\ldots,n$ are in place, the number of slots is
\begin{equation}\label{eq:height}
h_r=\sum_{v=r}^{n}d_v-(n-r)
   =1+\sum_{v=r}^{n}(d_v-1).
\end{equation}
Admissibility gives $h_r\geq1$ for $2\leq r\leq n$ and $h_1=0$.
Thus we can complete every partial construction.
We order the slots by their inorder positions, from left to right,
and define, for $0\leq k\leq h_r$,
\begin{equation}\label{eq:state}
f_{r,k}(x)=\sum_T x^{e_r(T)},
\end{equation}
where $T$ runs over the partial constructions at stage $r$ with exactly
$k$ slots to the left of $r$, and
\[
e_r(T)=\#\{v\in\{r,\ldots,n-1\}:v\text{ lies to the right of }v+1
\text{ in inorder}\}.
\]
The vertices already in $T$ stay in the same relative order when we
insert the remaining labels. Thus $e_r(T)$ counts the inverse descents
already determined by $T$.

Since $n\geq2$, the root has one or two children.
The initial sequences are
\begin{align}
(f_{n,0}(x),f_{n,1}(x))&=(1,1)
&&\text{if }d_n=1,\label{aa1}\\
(f_{n,0}(x),f_{n,1}(x),f_{n,2}(x))&=(0,1,0)
&&\text{if }d_n=2.\label{aa2}
\end{align}
Both satisfy condition \textup{(C)}.

Suppose $1\leq r<n$.
Consider a partial construction with $t$ slots to the left of $r+1$.
If we insert $r$ in slot $j+1$, we create an inverse descent exactly
when $t\leq j$. We count these insertions before we reserve the
child slots of $r$, which gives
\begin{equation}\label{eq:stage-g}
g_{r,j}(x)=x\sum_{t=0}^{j}f_{r+1,t}(x)
             +\sum_{t=j+1}^{h_{r+1}}f_{r+1,t}(x),
\qquad 0\leq j<h_{r+1}.
\end{equation}
We set $g_{r,j}(x)=0$ for $j<0$ or $j\geq h_{r+1}$.
If $d_r=0$, there are $j$ slots to the left of $r$.
If $d_r=2$, we reserve a slot on each side of $r$, so there are
$j+1$ slots to its left. If $d_r=1$, we have $j$ or $j+1$ slots to
its left according to whether we reserve the right or the left slot.
Hence, for $0\leq i\leq h_r=h_{r+1}-1+d_r$,
\begin{align}
f_{r,i}(x)&=g_{r,i}(x)
&&\text{if }d_r=0,\label{eq:leaf}\\
f_{r,i}(x)&=g_{r,i-1}(x)
&&\text{if }d_r=2,\label{eq:binary}\\
f_{r,i}(x)&=g_{r,i-1}(x)+g_{r,i}(x)
&&\text{if }d_r=1.\label{eq:unary}
\end{align}

We now induct downwards on $r$.
If $(f_{r+1,0}(x),\ldots,f_{r+1,h_{r+1}}(x))$ satisfies \textup{(C)},
then so does $(g_{r,0}(x),\ldots,g_{r,h_{r+1}-1}(x))$ by
Lemma~\ref{L2.2}.
If $d_r=0$, the sequence $(f_{r,0}(x),\ldots,f_{r,h_r}(x))$ is the
same as the sequence of $g_{r,j}(x)$.
If $d_r=2$, the sequence of $f_{r,i}(x)$ has an extra zero at each end.
If $d_r=1$, Lemma~\ref{L2.3} gives \textup{(C)} for the sequence
of $f_{r,i}(x)$.
Thus this sequence satisfies \textup{(C)} in all three cases.
At $r=1$, we have a complete tree and no slots remain. Hence
\[
f_{1,0}(x)=\sum_{\pi\in\mathcal C_{\bmd}}x^{\ides(\pi)}
=F_{\bmd}(x),
\]
which is real-rooted by \textup{(C)}.
\end{proof}

\begin{remark}\label{R1}
There is also an increasing insertion description of these classes.
For $\pi\in\mathcal C_{\bmd}$, occupy the positions of
$1,2,\ldots,n$ in this order, and let $H_i$ be one less than the number
of maximal blocks of consecutive occupied positions after inserting $i$.
The value $i$ has exactly $d_i$ smaller neighbors, so
$H_i-H_{i-1}=1-d_i$ for $2\leq i\leq n$.
Thus the down steps occur precisely at the pinnacle values.
\end{remark}

The following example illustrates the recurrence in the proof of
Proposition~\ref{P3.1}.

\begin{example}\label{E3.1}
Let $n=3$ and $\bmd=(0,0,2)$.
The initial sequence is
\[
(f_{3,0}(x),f_{3,1}(x),f_{3,2}(x))=(0,1,0).
\]
Equation~\eqref{eq:stage-g} gives $g_{2,0}(x)=1$ and $g_{2,1}(x)=x$.
Since $d_2=0$, we obtain
\[
(f_{2,0}(x),f_{2,1}(x))=(1,x).
\]
At the last step,
\[
F_{(0,0,2)}(x)=f_{1,0}(x)=x\cdot1+x=2x,
\]
as also follows from $\mathcal C_{(0,0,2)}=\{132,231\}$.
\end{example}

\section{Gamma-positivity}

Proposition~\ref{P3.1} gives real-rootedness for each admissible degree
vector.
We now use reversal to prove symmetry and $\gamma$-positivity, and then
sum over degree vectors to prove Theorem~\ref{T1.1}.

\begin{prop}\label{P3.2}
For every admissible $\bmd\in\{0,1,2\}^n$, the polynomial
$F_{\bmd}(x)$ is $\gamma$-positive with center of symmetry $(n-1)/2$.
More precisely,
\begin{equation}\label{eq:eta}
F_{\bmd}(x)=\sum_{q=0}^{\lfloor(n-1)/2\rfloor}
\gamma_{\bmd,q}x^q(1+x)^{n-1-2q}
\end{equation}
for nonnegative integers $\gamma_{\bmd,q}$.
Consequently, $xF_{\bmd}(x)$ is $\gamma$-positive with center of
symmetry $(n+1)/2$.
\end{prop}

\begin{proof}
Let $\pi^r$ be the reversal of $\pi$, defined by
$\pi^r(i)=\pi(n+1-i)$.
Reversal exchanges the left and right subtrees at every vertex
and preserves the number of children at each label.
It therefore maps $\mathcal C_{\bmd}$ bijectively to itself.
Since $(\pi^r)^{-1}(i)=n+1-\pi^{-1}(i)$, we have
$\ides(\pi^r)=n-1-\ides(\pi)$.
Therefore,
\[
F_{\bmd}(x)=\sum_{\pi\in\mathcal C_{\bmd}}x^{n-1-\ides(\pi)}
=x^{n-1}F_{\bmd}(1/x).
\]
By Proposition~\ref{P3.1}, $F_{\bmd}(x)$ is real-rooted.
Lemma~\ref{L2.4} now gives $\gamma_{\bmd,q}\geq0$.
The coefficient of $x^q$ in~\eqref{eq:eta} is $\gamma_{\bmd,q}$
plus an integer linear combination of the preceding coefficients
$\gamma_{\bmd,0},\ldots,\gamma_{\bmd,q-1}$.
Since $F_{\bmd}(x)$ has integer coefficients, each $\gamma_{\bmd,q}$
is an integer by induction on $q$.
For the last assertion, multiply both sides of~\eqref{eq:eta} by $x$.
\end{proof}

We now obtain the main theorem by summing the expansions of
Proposition~\ref{P3.2} over degree vectors with the prescribed pinnacle set.

\begin{proof}[Proof of Theorem~\ref{T1.1}]
Fix $n\geq1$ and $S\subseteq[n]$, and let
\[
\mathcal D_n(S)=\{\bmd\in\{0,1,2\}^n:
\bmd\text{ is admissible and }\{v\in[n]:d_v=2\}=S\}.
\]
By~\eqref{eq:degree-sets}, the classes $\mathcal C_{\bmd}$ with
$\bmd\in\mathcal D_n(S)$ partition the permutations with pinnacle set $S$.
Thus
\begin{equation}\label{eq:partition}
\widehat A^{\ides}_{n,S}(x)
=x\sum_{\bmd\in\mathcal D_n(S)}F_{\bmd}(x).
\end{equation}
We substitute~\eqref{eq:eta} into~\eqref{eq:partition} and set $j=q+1$.
This gives~\eqref{eq:main} with
\[
\gamma_{n,S,0}=0,\qquad
\gamma_{n,S,j}=\sum_{\bmd\in\mathcal D_n(S)}\gamma_{\bmd,j-1}
\quad\left(1\leq j\leq\left\lfloor\frac{n+1}{2}\right\rfloor\right).
\]
These are nonnegative integers by Proposition~\ref{P3.2}.
The same formula covers $\mathcal D_n(S)=\varnothing$, with every
coefficient equal to zero.
\end{proof}

The following corollary proves Conjecture~\ref{C1.1}.

\begin{coro}\label{C4.1}
For $n\geq1$ and $0\leq k\leq\lfloor(n-1)/2\rfloor$,
the polynomial $\widehat A_{n,k}(x)$ is $\gamma$-positive with
center of symmetry $(n+1)/2$.
\end{coro}

\begin{proof}
Since $|\Pin(\pi)|=\pk(\pi)$,
\[
\widehat A_{n,k}(x)
=\sum_{\substack{S\subseteq[n]\\|S|=k}}
\widehat A^{\ides}_{n,S}(x).
\]
By Theorem~\ref{T1.1}, each summand is $\gamma$-positive with center
of symmetry $(n+1)/2$. Since all summands have the same center,
we add their $\gamma$-coefficients term by term. Thus
$\widehat A_{n,k}(x)$ is $\gamma$-positive with center of symmetry
$(n+1)/2$.
\end{proof}

\section*{Acknowledgements}

The authors thank Cinna Davis for suggesting the approach used in Remark~\ref{R1}.


\end{document}